\pdfoutput=1
\documentclass[11pt]{amsart}
\usepackage[margin=1.15in]{geometry}
\usepackage{amssymb}
\usepackage{tikz-cd}
\usepackage[colorlinks=true,linkcolor=blue,citecolor=blue,urlcolor=blue]{hyperref}

\newtheorem{theorem}{Theorem}[section]
\newtheorem{proposition}[theorem]{Proposition}
\newtheorem{lemma}[theorem]{Lemma}
\newtheorem*{problem}{Problem}
\theoremstyle{remark}
\newtheorem{remark}[theorem]{Remark}

\DeclareMathOperator{\Hom}{Hom}
\DeclareMathOperator{\HH}{HH}
\DeclareMathOperator{\rad}{rad}
\DeclareMathOperator{\soc}{soc}
\DeclareMathOperator{\charac}{char}
\newcommand{\dimv}{\underline{\dim}\,}
\newcommand{\N}{\mathbb{N}}
\newcommand{\Z}{\mathbb{Z}}
\newcommand{\cC}{\mathcal{C}}
\newcommand{\cT}{\mathcal{T}}
\newcommand{\h}{\mathbf{h}}

\begin{document}

\title[Simple connectedness and the first Hochschild cohomology]{Simple connectedness and the first Hochschild\\ cohomology of tame algebras: two counterexamples}

\author{Egor Ignatev}
\address{Faculty of Mathematics and Mechanics, Saint Petersburg State University, Universitetsky prospekt 28, Peterhof, Saint Petersburg, 198504, Russia}
\email{ignatevgeorge@gmail.com}
\urladdr{https://www.tiktok.com/@egorignatev8}

\begin{abstract}
A.~Skowro\'nski asked whether a tame triangular algebra is simply connected if and only if its first Hochschild cohomology group vanishes. We show that neither implication holds. If the characteristic of the base field is different from~$2$, we give a tame triangular algebra of dimension~$15$ whose first Hochschild cohomology group vanishes but which is not simply connected. Over an arbitrary algebraically closed field we give a tame simply connected algebra of dimension~$25$ whose first Hochschild cohomology group is non-zero.
\end{abstract}


\maketitle

\section{Introduction}

Throughout, $k$ is an algebraically closed field, and an \emph{algebra} is a finite-dimensional, basic and connected $k$-algebra. Every algebra $A$ has a presentation $A\cong kQ/I$, where $Q$ is a finite connected quiver and $I$ is an admissible ideal of the path algebra $kQ$; the algebra $A$ is \emph{triangular} if $Q$ has no oriented cycle. Mart\'inez-Villa and de la Pe\~na~\cite{MP} associated with every presentation a fundamental group $\pi_1(Q,I)$, which in general depends on the presentation. Following Assem and Skowro\'nski~\cite{AS}, a triangular algebra $A$ is \emph{simply connected} if $\pi_1(Q,I)$ is trivial for \emph{every} presentation $A\cong kQ/I$.

Recall that the first Hochschild cohomology group $\HH^1(A)$ of $A$ with coefficients in $A$ is the space of $k$-linear derivations of $A$ modulo the inner ones. If $A$ is triangular, then for every presentation $A\cong kQ/I$ there is an injective map $\Hom(\pi_1(Q,I),k^+)\to\HH^1(A)$, where $k^+$ is the additive group of~$k$~\cite{AP}. In this context Skowro\'nski asked the following question \cite[Problem~1]{Sk}.

\begin{problem}
Let $A$ be a tame triangular algebra. Is it true that $A$ is simply connected if and only if $\HH^1(A)=0$?
\end{problem}

The answer is positive for many classes of algebras, for instance for representation-finite algebras~\cite{BL}, algebras derived equivalent to hereditary algebras~\cite{LM}, tame quasi-tilted algebras~\cite{ACT}, special biserial algebras~\cite{ABL} and tame algebras with a separating family of almost cyclic coherent Auslander--Reiten components~\cite{Ma}; see also the survey~\cite{As}. Without the tameness assumption the answer is negative: if $B$ is a tame hereditary algebra whose quiver is a tree and $M$ is an indecomposable regular $B$-module which is not a brick, then the one-point extension $B[M]$ is simply connected, but $\HH^1(B[M])\neq0$ \cite[Example~4.8(a)]{As}; these algebras are wild, since their Tits forms are not weakly non-negative, cf.~\cite{P}. We show that neither implication holds for tame algebras in general.

\begin{theorem}\label{thm:main}
The following assertions hold.
\begin{enumerate}
\item[\textup{(a)}] Assume $\charac k\neq2$. The $15$-dimensional algebra $C$ of Section~\ref{sec:C} is tame and triangular, $\HH^1(C)=0$, and $C$ is not simply connected.
\item[\textup{(b)}] The $25$-dimensional algebra $A$ of Section~\ref{sec:A} is tame and simply connected, and its first Hochschild cohomology group $\HH^1(A)$ is non-zero.
\end{enumerate}
\end{theorem}

Part (a) is Proposition~\ref{prop:C}; part (b) follows from Propositions~\ref{prop:HH} and~\ref{prop:sc} and Theorem~\ref{thm:tameA}. All verifications are elementary, except for tameness, where we use standard results on biserial algebras~\cite{CB2}, degenerations~\cite{Ge}, string algebras~\cite{WW,BR}, tame hereditary algebras~\cite{DR} and their tubular coextensions~\cite{Ri}.

Let us comment on the two examples. The algebra $C$ has a presentation with fundamental group $\Z/2$, which has no non-zero additive characters if $\charac k\neq2$; in characteristic~$2$ the first Hochschild cohomology group of $C$ does not vanish (Remark~\ref{rem:C}). For the algebra $A$ of~(b), one checks that $\HH^1(A)$ is one-dimensional, spanned by the class of a nilpotent derivation which maps an arrow to a parallel path; the possibility of such outer derivations is mentioned in \cite[Remark~5.11]{BRD}. By \cite[Theorem~A and Corollary~5.10]{BRD}, the maximal tori of the Lie algebra $\HH^1(A)$ of a simply connected algebra vanish, and this Lie algebra is nilpotent; part~(b) shows that, even for tame algebras, this cannot be improved to the vanishing of $\HH^1$. Finally, since $\HH^1(A)\neq0$, the algebra $A$ is not strongly simply connected~\cite{Sk}.

\section{Preliminaries}

\subsection{Conventions}
Paths are composed from left to right: if $\alpha\colon i\to j$ and $\beta\colon j\to l$ are arrows, then $\alpha\beta$ is a path from $i$ to $l$. Thus, for $A=kQ/I$, the space $e_iAe_j$ is spanned by the residue classes of the paths from $i$ to $j$; we use the same symbol for a path and its residue class, and write $J$ for the radical of $A$. Modules are finite-dimensional right modules. An $A$-module $M$ is identified with the representation of $(Q,I)$ given by the spaces $M_i=Me_i$ and, for each arrow $\alpha\colon i\to j$, the linear map $M_i\to M_j$, $m\mapsto m\alpha$. We put $\dimv M=(\dim_k M_i)_i$. For the definition of tame algebras we refer to~\cite{Dr,CB1}.

\subsection{Fundamental groups}
Let $I$ be an admissible ideal of $kQ$. A relation $\rho=\sum_{s=1}^m\lambda_su_s\in I$, where $u_1,\dots,u_m$ are pairwise distinct paths with a common source and a common target and $\lambda_s\in k^\times$, is \emph{minimal} if $m\ge2$ and $\sum_{s\in S}\lambda_su_s\notin I$ for every non-empty proper subset $S$ of $\{1,\dots,m\}$. The \emph{homotopy} $\sim$ is the smallest equivalence relation on the set of walks in~$Q$ which is compatible with concatenation and satisfies $\alpha\alpha^{-1}\sim e_i$ and $\alpha^{-1}\alpha\sim e_j$ for every arrow $\alpha\colon i\to j$, and $u_s\sim u_t$ for any two paths $u_s,u_t$ occurring in a common minimal relation. The homotopy classes of closed walks at a fixed vertex form the group $\pi_1(Q,I)$~\cite{MP}.

\begin{lemma}\label{lem:grading}
Let $G$ be an abelian group and $w\colon Q_1\to G$ a map; for a path put $w(\xi_1\cdots\xi_n)=\sum_tw(\xi_t)$. Suppose that $I$ is generated by elements each of which is a linear combination of paths of equal weight. Then any two paths occurring in a common minimal relation have equal weight. Consequently, $\xi_1^{\varepsilon_1}\cdots\xi_n^{\varepsilon_n}\mapsto\sum_t\varepsilon_tw(\xi_t)$ induces a group homomorphism $\pi_1(Q,I)\to G$.
\end{lemma}

\begin{proof}
The weights define a $G$-grading of $kQ$, and $I$ is a graded ideal, being generated by homogeneous elements. Hence the homogeneous components of an element of $I$ lie in $I$, and by minimality a minimal relation has only one non-zero homogeneous component. Thus the weight of a walk is invariant under homotopy.
\end{proof}

\subsection{Derivations}
For $z\in A$ we denote by $[z,-]$ the inner derivation $x\mapsto zx-xz$ of $A$.

\begin{lemma}\label{lem:der}
Let $A=kQ/I$ be triangular.
\begin{enumerate}
\item[\textup{(a)}] Every derivation of $A$ differs by an inner derivation from a derivation vanishing on all~$e_i$.
\item[\textup{(b)}] A derivation $D$ of $A$ with $D(e_i)=0$ for all $i$ maps each $e_iAe_j$ into itself, and $D$ is inner if and only if there are $z_i\in k$ such that $D(u)=(z_i-z_j)u$ for all $u\in e_iAe_j$ and all $i,j$.
\end{enumerate}
\end{lemma}

\begin{proof}
(a) Let $D$ be a derivation and $y=\sum_iD(e_i)e_i$. Applying $D$ to $e_j^2=e_j$ and to $e_je_i=0$ $(i\neq j)$ gives $e_jD(e_j)e_j=0$ and $e_jD(e_i)=-D(e_j)e_i$. Hence $e_jy=-D(e_j)(1-e_j)$ and $[y,e_j]=D(e_j)$ for all $j$, so $D-[y,-]$ vanishes on all~$e_j$.

(b) The first assertion follows from $D(e_iue_j)=e_iD(u)e_j$. If $D=[z,-]$ vanishes on all $e_i$, then $z$ commutes with all $e_i$, so $z\in\bigoplus_ie_iAe_i=\bigoplus_ike_i$ as $A$ is triangular; writing $z=\sum_iz_ie_i$ we get $D(u)=(z_i-z_j)u$ for $u\in e_iAe_j$. The converse is clear.
\end{proof}

\section{An algebra with \texorpdfstring{$\HH^1=0$}{HH1 = 0} which is not simply connected}\label{sec:C}

In this section $\charac k\neq2$. Let $C=kQ/I$, where
\[
Q\colon\quad
\begin{tikzcd}[column sep=2.6em]
0 \arrow[r,"p"] & 1 \arrow[r,shift left=1.1,"a"] \arrow[r,shift right=1.1,"b"'] & 2 \arrow[r,shift left=1.1,"c"] \arrow[r,shift right=1.1,"d"'] & 3 \arrow[r,"q"] & 4
\end{tikzcd}
\qquad\qquad I=(pa,\ cq,\ ac-bd,\ ad-bc).
\]

\begin{proposition}\label{prop:C}
The algebra $C$ is triangular and tame, $\dim_kC=15$, $\HH^1(C)=0$ and $\pi_1(Q,I)\neq1$. In particular, $C$ is not simply connected.
\end{proposition}

\begin{proof}
Clearly $Q$ has no oriented cycle.

(1) \emph{A basis.} All paths of length three lie in $I$: this is clear for $pac$, $pad$, $acq$, $bcq$, and
\[
pbc=p(bc-ad)+pad,\quad pbd=p(bd-ac)+pac,\quad adq=(ad-bc)q+bcq,\quad bdq=(bd-ac)q+acq.
\]
The span of $pa$, $cq$, $ac-bd$, $ad-bc$ and of all paths of length at least three is an ideal of $kQ$ containing the generators of $I$; hence it equals $I$. In particular, $I$ is admissible, the trivial paths, the six arrows and $pb$, $ac$, $ad$, $dq$ form a basis of $C$, and $pa=cq=0$, $bd=ac$, $bc=ad$ in~$C$.

(2) \emph{The fundamental group.} Let $w\colon Q_1\to\Z/2$ be given by $w(b)=w(d)=1$ and $w(p)=w(a)=w(c)=w(q)=0$. Each generator of $I$ is a linear combination of paths of equal weight, so Lemma~\ref{lem:grading} gives a homomorphism $\pi_1(Q,I)\to\Z/2$. It maps the class of the closed walk $ba^{-1}$ to~$1$. Hence $\pi_1(Q,I)\neq1$.

(3) \emph{$\HH^1(C)=0$.} By Lemma~\ref{lem:der} it suffices to show that every derivation $D$ with $D(e_i)=0$ for all $i$ is inner. By (1), $e_0Ce_1=kp$, $e_1Ce_2=ka\oplus kb$, $e_2Ce_3=kc\oplus kd$ and $e_3Ce_4=kq$; hence
\[
\begin{gathered}
D(p)=\lambda p,\qquad D(a)=r_{11}a+r_{12}b,\qquad D(b)=r_{21}a+r_{22}b,\\
D(q)=\lambda'q,\qquad D(c)=s_{11}c+s_{12}d,\qquad D(d)=s_{21}c+s_{22}d.
\end{gathered}
\]
Applying $D$ to $pa=0$ and to $cq=0$ gives $r_{12}\,pb=0$ and $s_{12}\,dq=0$, so $r_{12}=s_{12}=0$. Applying $D$ to $ac-bd=0$ and to $ad-bc=0$ and writing the results in the basis $ac,ad$ of $e_1Ce_3$, we obtain
\[
(r_{11}-r_{22}+s_{11}-s_{22})\,ac-(r_{21}+s_{21})\,ad=0,\qquad
(r_{11}-r_{22}-s_{11}+s_{22})\,ad-(r_{21}-s_{21})\,ac=0.
\]
As $\charac k\neq2$, this gives $r_{21}=s_{21}=0$, $r_{11}=r_{22}$ and $s_{11}=s_{22}$. Thus $D$ multiplies every arrow from $i$ to $i+1$ by a scalar $\mu_i$, and $D$ is inner by Lemma~\ref{lem:der}(b), with $z_0=0$ and $z_{i+1}=z_i-\mu_i$.

(4) \emph{Tameness.} Recall that an algebra is \emph{biserial} if the radical of every indecomposable projective left or right module is the sum of two uniserial modules whose intersection is zero or simple. The anti-automorphism of $kQ$ which interchanges $e_i$ and $e_{4-i}$ and the arrows $p\leftrightarrow q$, $a\leftrightarrow c$, $b\leftrightarrow d$ maps $I$ onto $I$; hence $C\cong C^{\mathrm{op}}$, and it suffices to consider right modules. By~(1),
\[
\begin{gathered}
\rad e_0C=pC,\qquad \rad e_1C=(a+b)C\oplus(a-b)C,\\
\rad e_2C=(c+d)C+(c-d)C,\qquad \rad e_3C=qC,\qquad \rad e_4C=0,
\end{gathered}
\]
where $pC=kp\oplus kpb$, $(a\pm b)C=k(a\pm b)\oplus k(ac\pm ad)$, $(c\pm d)C=k(c\pm d)\oplus k\,dq$ and $qC=kq$ are uniserial, and $(c+d)C\cap(c-d)C=k\,dq$ is simple. So $C$ is biserial, and therefore tame by Crawley-Boevey's theorem~\cite{CB2}.
\end{proof}

\begin{remark}\label{rem:C}
For the algebra $C$ the assumption $\charac k\neq2$ cannot be dropped. Indeed, if $\charac k=2$ and $C$ is given by the same quiver and relations, then the weight $w$ from the proof of Proposition~\ref{prop:C}, with $\Z/2$ identified with the prime field of~$k$, defines a derivation $u\mapsto w(u)u$ of $C$; it vanishes on $a$ but not on $b$, so it is not inner by Lemma~\ref{lem:der}(b), and $\HH^1(C)\neq0$, in accordance with~\cite{AP}. Note also that for $\charac k\neq2$ the algebra $C$ is biserial but not special biserial: a special biserial algebra whose first Hochschild cohomology group vanishes is representation-finite~\cite{ABL}, whereas $C$ has the Kronecker algebra as a quotient.
\end{remark}

\section{A simply connected algebra with \texorpdfstring{$\HH^1\neq0$}{HH1 not 0}}\label{sec:A}

Let $A=kQ/I$, where $Q$ is the quiver
\[
\begin{tikzcd}[column sep=2.8em,row sep=1.5em]
 & 2 \arrow[r,"\delta"] \arrow[dd,"\gamma"'] & 4 \arrow[dr,"y_1"] & & \\
1 \arrow[ur,"\alpha"] \arrow[dr,"\beta"'] & & & 6 \arrow[r,"\nu"] & 7 \\
 & 3 \arrow[uur,"x_1"' near start] \arrow[r,"x_2"'] & 5 \arrow[ur,"y_2"'] & &
\end{tikzcd}
\]
and $I$ is the ideal generated by
\[
\gamma x_1,\qquad \beta x_2,\qquad \alpha\gamma x_2,\qquad \alpha\delta-\beta x_1,\qquad \delta y_1-\gamma x_2y_2,\qquad \Theta\nu,\qquad\text{where }\ \Theta=x_1y_1-x_2y_2 .
\]
Thus $A$ is defined by three zero relations and three commutativity relations. We write $P_{ij}$ for the set of paths from $i$ to $j$.

\begin{lemma}\label{lem:basisA}
The ideal $I$ has the basis consisting of
\[
\alpha\delta-\beta x_1,\quad \alpha\gamma x_1,\quad \beta x_2,\quad \alpha\gamma x_2,\quad \gamma x_1,\quad \delta y_1-\gamma x_2y_2,\quad \gamma x_1y_1,\quad \Theta\nu
\]
and the thirteen paths in $P_{16}\cup P_{17}\cup P_{27}$. Consequently, $I$ is admissible, $\dim_kA=25$, and the trivial paths, the nine arrows and
\[
\alpha\gamma,\quad \beta x_1,\quad \gamma x_2,\quad \gamma x_2y_2,\quad x_1y_1,\quad x_2y_2,\quad y_1\nu,\quad y_2\nu,\quad x_1y_1\nu
\]
form a basis of $A$. In particular, $\beta$ and $\alpha\gamma$ are linearly independent in $A$, and $\alpha\delta=\beta x_1$, $\delta y_1=\gamma x_2y_2$ and $x_1y_1\nu=x_2y_2\nu$ are non-zero in $A$.
\end{lemma}

\begin{proof}
Let $W$ be the span of the listed elements of $kQ$; they are linearly independent. The space $W$ contains the generators of $I$ and is closed under left and right multiplication by arrows; the only products for which this is not immediate are $(\alpha\delta-\beta x_1)y_1,\ \alpha(\delta y_1-\gamma x_2y_2)\in kP_{16}$, $\beta\Theta\nu\in kP_{17}$ and $\gamma\Theta\nu,\ (\delta y_1-\gamma x_2y_2)\nu\in kP_{27}$. Hence $I\subseteq W$. Conversely, every path in $P_{16}\cup P_{17}\cup P_{27}$ contains one of $\gamma x_1$, $\beta x_2$, $\alpha\gamma x_2$, $\alpha\delta y_1$, $\beta x_1y_1$, $\gamma x_2y_2\nu$, $\delta y_1\nu$, and the last four lie in $I$:
\[
\alpha\delta y_1=\alpha(\delta y_1-\gamma x_2y_2)+\alpha\gamma x_2\cdot y_2,\qquad
\beta x_1y_1=\alpha\delta y_1-(\alpha\delta-\beta x_1)y_1,
\]
\[
\gamma x_2y_2\nu=\gamma x_1\cdot y_1\nu-\gamma\Theta\nu,\qquad
\delta y_1\nu=(\delta y_1-\gamma x_2y_2)\nu+\gamma x_2y_2\nu .
\]
Hence $W\subseteq I$, and so $W=I$. Since $\dim_k kQ=46$ and $\dim_kW=21$, the remaining assertions follow by inspection of the spaces $e_ikQe_j$.
\end{proof}

\begin{proposition}\label{prop:HH}
$\HH^1(A)\neq0$.
\end{proposition}

\begin{proof}
Let $N$ be the derivation of $kQ$ with $N(e_i)=0$ for all $i$, $N(\beta)=\alpha\gamma$, and $N(\xi)=0$ for all arrows $\xi\neq\beta$. Then $N(\alpha\delta-\beta x_1)=-\alpha\gamma x_1\in I$ and $N(\beta x_2)=\alpha\gamma x_2\in I$, and $N$ vanishes on the other four generators of $I$. Since $N$ is a derivation, $N(I)\subseteq I$, so $N$ induces a derivation of $A$, again denoted by~$N$. If $N$ were inner, Lemma~\ref{lem:der}(b) would give $N(\beta)\in k\beta$, contradicting the linear independence of $\beta$ and $\alpha\gamma$ in $A$ (Lemma~\ref{lem:basisA}).
\end{proof}

\begin{proposition}\label{prop:sc}
$A$ is simply connected.
\end{proposition}

\begin{proof}
Clearly $A$ is triangular. Let $A\cong kQ'/I'$ be a presentation. Then $Q'$ is the quiver of $A$, and we identify $Q'$ with $Q$. Since any two complete sets of primitive orthogonal idempotents of $A$ are conjugate, we may assume, composing with an inner automorphism of $A$ (which does not change the kernel), that the presentation is given by a surjective homomorphism $\varphi\colon kQ\to A$ with kernel $I'$ and $\varphi(e_i)=e_i$ for all $i$. For an arrow $\xi\colon i\to j$ we have $\varphi(\xi)\in e_iJe_j\setminus J^2$. By Lemma~\ref{lem:basisA}, $e_iJe_j=k\xi$ for $\xi\neq\beta$, while $e_1Je_3=k\beta\oplus k\alpha\gamma$ with $\alpha\gamma\in J^2$. Hence $\varphi(\xi)=\lambda_\xi\xi$ for $\xi\neq\beta$ and $\varphi(\beta)=\lambda_\beta\beta+s\,\alpha\gamma$ for some $\lambda_\xi\in k^\times$ and $s\in k$. As $\alpha\gamma x_1=0$ in $A$, we get $\varphi(\beta x_1)=\lambda_\beta\lambda_{x_1}\beta x_1$. Using Lemma~\ref{lem:basisA} we conclude that $I'$ contains elements
\[
\alpha\delta-t_1\,\beta x_1,\qquad \delta y_1-t_2\,\gamma x_2y_2,\qquad x_1y_1\nu-t_3\,x_2y_2\nu\qquad(t_1,t_2,t_3\in k^\times),
\]
and that none of the six paths occurring here lies in $I'$. Thus these are minimal relations of $(Q,I')$, and
\[
\alpha\delta\sim\beta x_1,\qquad \delta y_1\sim\gamma x_2y_2,\qquad x_1y_1\nu\sim x_2y_2\nu .
\]
Cancelling, we obtain successively $y_1\sim x_1^{-1}x_2y_2$, $\delta\sim\gamma x_2y_2y_1^{-1}\sim\gamma x_1$ and $\beta\sim\alpha\delta x_1^{-1}\sim\alpha\gamma$. So each of the arrows $\beta,\delta,y_1$ is homotopic to a walk in the tree $T$ formed by the arrows $\alpha,\gamma,x_1,x_2,y_2,\nu$. Consequently every closed walk is homotopic to a closed walk in $T$, hence to a trivial walk, and $\pi_1(Q,I')=1$.
\end{proof}

\section{Tameness of \texorpdfstring{$A$}{A}}\label{sec:tame}

In this section we prove that $A$ is tame. We show that every indecomposable $A$-module is a module over one of two quotients $A_1$ and $A_2$ of $A$ (Proposition~\ref{prop:split}), and that these quotients are tame (Lemmas~\ref{lem:A1} and~\ref{lem:A2}).

Let $e=e_3+e_4+e_5+e_6$. By Lemma~\ref{lem:basisA}, $\Lambda=eAe$ is the path algebra of the full subquiver $\Delta$ of $Q$ with vertices $3,4,5,6$, a tame hereditary algebra of type $\tilde{\mathbb A}_3$. Let $E$ be the $\Lambda$-module with $E_3=E_4=E_5=E_6=k$ on which $x_1,x_2,y_1,y_2$ act as the identity. We regard $\Lambda$-modules as $A$-modules annihilated by $e_1$, $e_2$, $e_7$, and put
\[
A_1=A/Ae_7A,\qquad A_2=A/A(e_1+e_2)A .
\]
Thus $A_1$ is given by the quiver $Q\setminus\{7\}$ and the first five generators of $I$, while $A_2$ is given by the quiver obtained from $\Delta$ by adding the vertex $7$ and the arrow~$\nu$, with the single relation $\Theta\nu=0$.

\begin{lemma}\label{lem:hom}
Let $Z$ be an $A_1$-module and $\varphi\colon Z_6\to k$ a linear form with $\varphi(Z_3\Theta)=0$. Then there is $f\in\Hom_{A_1}(Z,E)$ with $f_6=\varphi$.
\end{lemma}

\begin{proof}
Put $f_1=f_2=0$, $f_6=\varphi$, and $f_4(z)=\varphi(zy_1)$, $f_5(z)=\varphi(zy_2)$, $f_3(z)=\varphi(zx_1y_1)=\varphi(zx_2y_2)$. Clearly $f$ commutes with the actions of $x_1,x_2,y_1,y_2$ and $\alpha$. Compatibility with $\beta,\gamma,\delta$ means that $\varphi(z\beta x_1y_1)=0$ for $z\in Z_1$ and $\varphi(z\gamma x_1y_1)=\varphi(z\delta y_1)=0$ for $z\in Z_2$. This holds because $\beta x_1y_1=0$, $\gamma x_1=0$ and $\delta y_1=\gamma x_2y_2$ in $A_1$ (Lemma~\ref{lem:basisA}), so that $\varphi(z\delta y_1)=\varphi(z\gamma x_2y_2)=\varphi(z\gamma x_1y_1)$.
\end{proof}

We recall standard facts on the tame hereditary algebra $\Lambda$, see \cite{DR}, \cite[Chapter~3]{Ri} or \cite[Chapters~XI--XIII]{SS1}. Every indecomposable $\Lambda$-module is preprojective, regular or preinjective; there are no non-zero homomorphisms from regular to preprojective modules, and none from preinjective to preprojective or regular modules. The \emph{defect} $\partial(X)=\dim X_3-\dim X_6$ is negative, zero or positive on indecomposable preprojective, regular or preinjective modules, respectively. The regular modules form a family of pairwise orthogonal tubes, and in each tube the dimension vectors of the simple regular modules add up to $\h=(1,1,1,1)$.

The module $E$ is a brick with $\partial(E)=0$, and every proper non-zero submodule of $E$ is indecomposable of dimension vector $(0,0,0,1)$, $(0,1,0,1)$, $(0,0,1,1)$ or $(0,1,1,1)$, hence of negative defect. Thus $E$ is simple regular, and as $\dimv E=\h$, its tube $\cT$ is homogeneous; all modules in $\cT$ have dimension vectors in $\N\h$. Let $\cC$ be the class of $\Lambda$-modules all of whose indecomposable summands are preprojective or lie in $\cT$. Then:
\begin{enumerate}
\item[(C1)] $\cC$ is closed under submodules;
\item[(C2)] $\partial(X)\le0$ for $X\in\cC$, and if moreover $\partial(X)=0$, then $\dimv X\in\N\h$;
\item[(C3)] $\Hom_\Lambda(X,E)=0$ for every $\Lambda$-module $X$ without indecomposable summands in $\cC$.
\end{enumerate}

\begin{lemma}\label{lem:key}
Let $Z$ be an indecomposable $A_1$-module with $Z_1\oplus Z_2\neq0$. Then \mbox{$\Hom_{A_1}(Z,E)=0$}; consequently $Z_6=Z_3\Theta$.
\end{lemma}

\begin{proof}
No arrow starts in $\{3,4,5,6\}$ and ends in $\{1,2\}$; hence $Ze=Z_3\oplus Z_4\oplus Z_5\oplus Z_6$ is an $A_1$-submodule of $Z$ on which $\alpha,\beta,\gamma,\delta$ act as zero, and its $A_1$-submodules are its $\Lambda$-submodules. Write $Ze=U\oplus U'$ with $U\in\cC$ and $U'$ without indecomposable summands in $\cC$, and let $\pi\colon Ze\to U$ be the projection. We claim that
\[
\pi(Z_2\gamma)=\pi(Z_2\delta)=\pi(Z_1\beta)=0 .
\]
Let $z\in Z_2$ and $u=\pi(z\gamma)$. As $\gamma x_1=0$, we have $ux_1=0$, so the submodule $u\Lambda$ of $U$ is spanned by $u$, $ux_2$, $ux_2y_2$. If $u\neq0$, then $\dim(u\Lambda)_3=1\ge\dim(u\Lambda)_6$ and $(u\Lambda)_4=0$, so $\partial(u\Lambda)\ge0$ and $\dimv u\Lambda\notin\N\h$, contradicting (C1) and (C2). Hence $u=0$. Next let $v=\pi(z\delta)$. Then $vy_1=\pi(z\delta y_1)=\pi(z\gamma x_2y_2)=\pi(z\gamma)x_2y_2=0$, so $v\Lambda=kv$, and if $v\neq0$, then $\dimv v\Lambda=(0,1,0,0)$ contradicts (C2). Hence $v=0$. Finally, for $z\in Z_1$ and $w=\pi(z\beta)$ we have $wx_2=\pi(z\beta x_2)=0$, so $w\Lambda$ is spanned by $w$, $wx_1$, $wx_1y_1$, and the argument used for $u$ (now with $(w\Lambda)_5=0$) gives $w=0$.

By the claim, $Z_1\oplus Z_2\oplus U'$ is a submodule of $Z$, and $Z=U\oplus(Z_1\oplus Z_2\oplus U')$. As $Z$ is indecomposable and $Z_1\oplus Z_2\neq0$, we get $U=0$. Every $f\in\Hom_{A_1}(Z,E)$ vanishes on $Z_1\oplus Z_2$, and its restriction to $Ze=U'$ is zero by (C3). Hence $\Hom_{A_1}(Z,E)=0$, and $Z_6=Z_3\Theta$ by Lemma~\ref{lem:hom}.
\end{proof}

\begin{proposition}\label{prop:split}
Every indecomposable $A$-module is annihilated by $e_7$ or by $e_1+e_2$.
\end{proposition}

\begin{proof}
Since $\Theta\nu$ is the only generator of $I$ involving $\nu$, an $A$-module $M$ is the same as an $A_1$-module $Z$ (the restriction of $M$ to the vertices $1,\dots,6$), a vector space $M_7$ and a linear map $Z_6\to M_7$, $m\mapsto m\nu$, with $Z_3\Theta\nu=0$. Write $Z=Z'\oplus Z''$, where $Z'$ is the sum of the indecomposable summands of $Z$ not annihilated by $e_1+e_2$. By Lemma~\ref{lem:key}, $Z'_6=Z'_3\Theta$, so $Z'_6\nu=0$. Hence $M=Z'\oplus(Z''\oplus M_7)$ as $A$-modules. If $M$ is indecomposable, then either $Z'=0$, that is, $M(e_1+e_2)=0$, or $M=Z'$, that is, $Me_7=0$.
\end{proof}

\begin{lemma}\label{lem:A1}
$A_1$ is tame.
\end{lemma}

\begin{proof}
Let $Q^\circ=Q\setminus\{7\}$. For $t\in k$ let $I_t\subseteq kQ^\circ$ be the ideal generated by
\[
\gamma x_1,\quad \beta x_2,\quad \alpha\gamma x_2,\quad \beta x_1y_1,\quad \alpha\delta-t\,\beta x_1,\quad \delta y_1-t\,\gamma x_2y_2,
\]
and $A_1(t)=kQ^\circ/I_t$. Since $\beta x_1y_1\in I$ (Lemma~\ref{lem:basisA}), $A_1(1)=A_1$; for $t\neq0$ the automorphism of $kQ^\circ$ multiplying $\beta$ and $y_2$ by $t$ maps $I_1$ onto $I_t$, so $A_1(t)\cong A_1$. As in the proof of Lemma~\ref{lem:basisA} one checks that for every $t\in k$ the ideal $I_t$ has the basis
\[
\alpha\delta-t\,\beta x_1,\quad \alpha\gamma x_1,\quad \beta x_2,\quad \alpha\gamma x_2,\quad \gamma x_1,\quad \delta y_1-t\,\gamma x_2y_2,\quad \gamma x_1y_1
\]
together with the five paths in $P_{16}$. Hence the trivial paths, the eight arrows and $\alpha\gamma$, $\beta x_1$, $\gamma x_2$, $\gamma x_2y_2$, $x_1y_1$, $x_2y_2$ form a basis of $A_1(t)$ for every $t$, and the structure constants with respect to this basis are polynomials in $t$. Therefore $A_1(0)$ lies in the closure of the $\mathrm{GL}_{20}(k)$-orbit of $A_1$ in the variety of $20$-dimensional algebras, that is, $A_1$ degenerates to
\[
A_1(0)=kQ^\circ/(\gamma x_1,\ \beta x_2,\ \alpha\gamma x_2,\ \beta x_1y_1,\ \alpha\delta,\ \delta y_1).
\]
The algebra $A_1(0)$ is a string algebra: it is defined by paths, at most two arrows start and at most two arrows end at each vertex, and the non-zero paths of length two are $\alpha\gamma$, $\beta x_1$, $\gamma x_2$, $x_1y_1$, $x_2y_2$, so that for each arrow $\xi$ there is at most one arrow $\eta$ with $\xi\eta\neq0$ and at most one arrow $\zeta$ with $\zeta\xi\neq0$. String algebras are tame \cite{WW,BR}. Hence $A_1$ is tame by a theorem of Gei\ss~\cite{Ge}.
\end{proof}

\begin{lemma}\label{lem:A2}
$A_2$ is tame.
\end{lemma}

\begin{proof}
The algebra $A_2$ is obtained from $\Lambda$ by adding the sink $7$ and the arrow $\nu$ with the relation $\Theta\nu=0$; in other words, $A_2$ is the one-point coextension of $\Lambda$ by $E$ (the indecomposable injective $A_2$-module $I(7)$ satisfies $I(7)/\soc I(7)\cong E$). The tubular type of $\Lambda$ is $(2,2)$, and $E$ is a simple regular module from a homogeneous tube. Hence $A_2$ is a tubular coextension of $\Lambda$ of extension type $(2,2,2)$, which is domestic. Therefore $A_2$ is a tilted algebra of Euclidean type $\tilde{\mathbb D}_4$, in particular tame; see \cite[4.9]{Ri} and \cite[Section~XVII.4]{SS2}.
\end{proof}

\begin{theorem}\label{thm:tameA}
$A$ is tame.
\end{theorem}

\begin{proof}
By Proposition~\ref{prop:split}, every indecomposable $A$-module is a module over $A_1$ or over $A_2$. Since $A_1$ and $A_2$ are tame (Lemmas~\ref{lem:A1} and~\ref{lem:A2}), it follows directly from the definition of tameness that $A$ is tame.
\end{proof}

\end{document}